\documentclass[12pt,english]{amsart}
\usepackage{amsthm}
\usepackage{amssymb}
\usepackage{esint}
\usepackage{babel}
\usepackage[unicode=true,pdfusetitle,
 bookmarks=true,bookmarksnumbered=false,bookmarksopen=false,
 breaklinks=false,pdfborder={0 0 1},backref=false,colorlinks=true,
 linkcolor=blue,citecolor=blue,urlcolor=blue]
 {hyperref}

\calclayout

\makeatletter
\numberwithin{equation}{section}
\theoremstyle{plain}
\newtheorem{thm}{\protect\theoremname}
\theoremstyle{plain}
\newtheorem{cor}[thm]{\protect\corollaryname}
\theoremstyle{plain}
\newtheorem{lem}[thm]{\protect\lemmaname}
\makeatother

\providecommand{\corollaryname}{Corollary}
\providecommand{\lemmaname}{Lemma}
\providecommand{\theoremname}{Theorem}

\begin{document}
\title{A remark on roots of \texorpdfstring{$BMO$}{BMO} functions}
\author{Quan Tran}
\address{Quan Tran, Temple University Japan, Setagayaku, Tokyo 154-0004 Japan}
\email{minh.quan.tran@tuj.temple.edu}
\begin{abstract}
Given $a>0$ let $\sqrt[a]{BMO}$ be the class of non-negative functions
$b$ such that $b^{a}\in BMO$. We show that the class of non-negative
bounded functions is a proper subset of $\bigcap_{a\geq1}\sqrt[a]{BMO}$.
We also show that $\log\left(e+\left|f\right|\right)$ belongs to
this intersection for every $f\in BMO$, and that $\left\Vert b\right\Vert _{L^{\infty}}=\lim_{a\rightarrow\infty}\left\Vert b^{a}\right\Vert _{BMO}^{1/a}$
for every non-negative function $b$ that is not almost everywhere constant.
\end{abstract}

\maketitle

\section{Introduction}

In this note all functions are real valued and are defined
on $\mathbb{R}^{n}$. We denote a cube in $\mathbb{R}^{n}$ as $Q$,
and denote by $\left|E\right|$ the Lebesgue measure of a measurable
set $E$. Given $f\in L_{loc}^{1}\left(\mathbb{R}^{n}\right)$ and
a cube $Q$ we write
\[
f_{Q}=\fint_{Q}f\,dx=\frac{1}{\left|Q\right|}\int_{Q}f\left(x\right)dx.
\]
A function $b\in L_{loc}^{1}\left(\mathbb{R}^{n}\right)$ is in $BMO$
if
\[
\left\Vert b\right\Vert _{BMO}=\sup_{Q}\fint_{Q}\left|b\left(x\right)-b_{Q}\right|dx<\infty,
\]
where the supremum is taken over all cubes $Q$. Every bounded function
is in $BMO$, but $BMO$ also contains unbounded functions such as $\log\left|x\right|$ (see \cite[Example 6.1.5]{Grafakos2024}).
We will prove some results for a family of classes related
to $BMO$.

Given a linear operator $T$ and a function $b$, define the commutator
\[
T_{b}^{1}f\left(x\right)=\left[b,T\right]f\left(x\right)=b\left(x\right)Tf\left(x\right)-T\left(bf\right)\left(x\right),
\]
and for $m\geq2$ define the iterated commutator $T_{b}^{m}f=\left[b,T_{b}^{m-1}\right]f$.
In \cite{CruzUribeMoenTran2023} Cruz-Uribe, Moen and the author proved
two weight inequalities for $T_{b}^{m}$, where $T$ is a Calder\'on-Zygmund
operator, and showed that the conditions on the weights can be weakened
if we choose $b$ to be in a smaller class than $BMO$. To describe
these classes we need some definitions. A function $\Phi:\left[0,\infty\right)\rightarrow\left[0,\infty\right)$
is called a Young function if it is increasing, convex, $\Phi\left(0\right)=0$
and $\frac{\Phi\left(t\right)}{t}\rightarrow\infty$ as $t\rightarrow\infty$.
For a Young function $\Phi$ we define the Orlicz average on a cube
$Q$ of a function $f$ by
\[
\left\Vert f\right\Vert _{\Phi,Q}=\inf\left\{ \lambda>0:\fint_{Q}\Phi\left(\frac{\left|f\left(x\right)\right|}{\lambda}\right)dx\leq1\right\} .
\]
Given a Young function $\Phi$, the oscillation class $\mathsf{Osc}\left(\Phi\right)$
is the class of functions $b\in L_{loc}^{1}\left(\mathbb{R}^{n}\right)$
which satisfy
\[
\left\Vert b\right\Vert _{\mathsf{Osc}\left(\Phi\right)}=\sup_{Q}\left\Vert b-b_{Q}\right\Vert _{\Phi,Q}<\infty.
\]
When $\Phi\left(t\right)=\exp\left(t^{a}\right)-1$ for some $a\geq1$,
we write $\mathsf{Osc}\left(\exp L^{a}\right)$ instead of $\mathsf{Osc}\left(\Phi\right)$.
The classes $\mathsf{Osc}\left(\exp L^{a}\right)$ are related to
the roots of $BMO$ functions, which were considered in \cite{CruzUribeMoenTran2023}.
For $a>0$ let
\begin{equation}
\sqrt[a]{BMO}=\left\{ b\in L_{loc}^{1}\left(\mathbb{R}^{n}\right):b\geq0\text{ and }b^{a}\in BMO\right\} ,\label{eq:root}
\end{equation}
where $b\geq0$ means that $b\left(x\right)\geq0$ for almost every
$x$. We make a convention that $\Vert b^a \Vert _{BMO} = \infty$ if $b\notin \sqrt[a]{BMO}$. Functions $b$ with $b^{a}\in BMO$ appeared before in
the paper by Johnson and Neugebauer \cite[Corollary 2]{JohnsonNeugebauer1993}.
If $a\geq1$ then $\sqrt[a]{BMO}\subseteq BMO$: this is clear for $a=1$,
and for $a>1$ it follows from Lemma \ref{lem:nested} below.
It was proved in \cite[Theorem 1.5]{CruzUribeMoenTran2023} that if
$a>1$, then
\begin{equation}
\sqrt[a]{BMO}\subseteq\mathsf{Osc}\left(\exp L^{a}\right)\quad\text{and}\quad\left\Vert b\right\Vert _{\mathsf{Osc}\left(\exp L^{a}\right)}\lesssim\left\Vert b^{a}\right\Vert _{BMO}^{\frac{1}{a}}.\label{eq:Osc}
\end{equation}

The class $\sqrt[a]{BMO}$ is interesting when $a$ is large because
of the following result \cite[Corollary 1.6]{CruzUribeMoenTran2023}.
Suppose that $T$ is a Calder\'on-Zygmund operator, $1<p<\infty$,
$m\geq1$, $\delta>0$, and that a pair of weights $\left(u,v\right)$
satisfies
\begin{multline*}
\mathsf{K}=\sup_{Q}\big\Vert u^{\frac{1}{p}}\big\Vert_{A,Q}\big\Vert v^{-\frac{1}{p}}\big\Vert_{L^{p'}\left(\log L\right)^{p'-1+\delta},Q}\\
+\sup_{Q}\big\Vert u^{\frac{1}{p}}\big\Vert_{L^{p}\left(\log L\right)^{p-1+\delta},Q}\big\Vert v^{-\frac{1}{p}}\big\Vert_{D,Q}<\infty,
\end{multline*}
where $A$ and $D$ are Young functions with $\bar{A}\in B_{p'}$
and $\bar{D}\in B_{p}$ (see \cite{CruzUribeMoenTran2023}
for this notation). If $b\in\sqrt[a]{BMO}$ for $a>\max\left\{ p,p'\right\} \frac{m}{\delta}$,
then
\begin{equation}
\left\Vert T_{b}^{m}f\right\Vert _{L^{p}\left(u\right)}\lesssim\mathsf{K}\left\Vert b^{a}\right\Vert _{BMO}^{\frac{m}{a}}\left\Vert f\right\Vert _{L^{p}\left(v\right)}.\label{eq:commutator}
\end{equation}
In particular, as it was noticed in \cite{CruzUribeMoenTran2023},
if $b\in\bigcap_{k=1}^{\infty}\sqrt[k]{BMO}$ then one obtains ``the
same sufficient bump conditions for commutators that hold for CZOs
themselves''.

Every non-negative bounded function belongs to $\bigcap_{k=1}^{\infty}\sqrt[k]{BMO}$,
because all the powers of a bounded function are bounded. However,
bounded functions are not interesting in (\ref{eq:commutator}), since
for bounded $b$ the boundedness of $T_{b}^{m}$ follows from the
boundedness of $T$. Hence it is natural to ask whether $\bigcap_{k=1}^{\infty}\sqrt[k]{BMO}$
contains anything else. Let
\[
L_{+}^{\infty}=\left\{ b\in L^{\infty}\left(\mathbb{R}^{n}\right):b\geq0\right\} .
\]
Is $L_{+}^{\infty}$ a proper subset of $\bigcap_{k=1}^{\infty}\sqrt[k]{BMO}$,
or are these two classes equal? Notice that we need to use $L_{+}^{\infty}$
instead of $L^{\infty}$ in this question, because by (\ref{eq:root})
the functions in $\sqrt[a]{BMO}$ are non-negative. The purpose of
this note is to answer this question. By Lemma \ref{lem:nested}
below, $\bigcap_{k=1}^{\infty}\sqrt[k]{BMO}=\bigcap_{a\geq1}\sqrt[a]{BMO}$,
and we state our results for the latter.
\begin{thm}
\label{thm:proper}The following statements hold.
\begin{enumerate}
\item[(a)] If $b\in L_{+}^{\infty}$, then $b\in\sqrt[a]{BMO}$ for every
$a>0$ and $\left\Vert b^{a}\right\Vert _{BMO}\leq\left\Vert b\right\Vert _{L^{\infty}}^{a}$.
\item[(b)] Let
\[
b_{0}\left(x\right)=\begin{cases}
\log\log\dfrac{1}{\left|x\right|}, & 0<\left|x\right|<e^{-1},\\
0, & \text{otherwise.}
\end{cases}
\]
Then $b_{0}$ is non-negative and unbounded, and $b_{0}\in\sqrt[a]{BMO}$
for every $a>0$.
\end{enumerate}
Consequently,
\[
L_{+}^{\infty}\subsetneq\bigcap_{a\geq1}\sqrt[a]{BMO}.
\]
\end{thm}

Thus, by (\ref{eq:Osc}) the unbounded function $b_{0}$ belongs to
$\mathsf{Osc}\left(\exp L^{a}\right)$ for every $a>1$, and under
the hypotheses of \cite[Corollary 1.6]{CruzUribeMoenTran2023} the
inequality (\ref{eq:commutator}) holds with $b=b_{0}$ for every
$a>\max\left\{ p,p'\right\} \frac{m}{\delta}$.

The function $b_{0}$ is not new. Recall that a function $f\in BMO$
has vanishing mean oscillation, and we write $f\in VMO$, if
\[
\lim_{\delta\rightarrow0^{+}}\sup_{\left|Q\right|\leq\delta}\fint_{Q}\left|f\left(x\right)-f_{Q}\right|dx=0.
\]
The space $VMO$ was introduced by Sarason \cite[Section 2, p.~392]{Sarason1975}.
The double logarithm is a known example of an unbounded function in
$VMO$. For instance, Brezis and Nirenberg \cite[Example 4, p.~211]{BrezisNirenberg1995}
showed that the function $\log\left|\log\left|x\right|\right|$, which
is equal to $b_{0}\left(x\right)$ when $0<\left|x\right|<e^{-1}$,
is in $VMO$ on a bounded domain containing the origin; and the proof
uses Sobolev spaces. We do not use the space
$VMO$ in the remainder of this note.

The proof of (b) uses two facts. The first one is that $\log\frac{1}{\left|x\right|}$
belongs to $BMO$. The second one is a lemma of Johnson and Neugebauer
\cite[Lemma 1]{JohnsonNeugebauer1993}, which says that the composition
of a H\"older continuous function with a $BMO$ function belongs to
$BMO$. The same idea gives the following result, which shows that
every unbounded function in $BMO$ produces an unbounded function
in $\bigcap_{a\geq1}\sqrt[a]{BMO}$. Let
\begin{equation}
L_{1}=1\quad\text{and}\quad L_{a}=a\left(\frac{a-1}{e}\right)^{a-1}\quad\text{for }a>1.\label{eq:La}
\end{equation}

\begin{thm}
\label{thm:log}Suppose that $f\in BMO$ and let $b=\log\left(e+\left|f\right|\right)$.
Then $b\in\sqrt[a]{BMO}$ for every $a>0$, and if $a\geq1$ then
\postdisplaypenalty=10000 % no page break between the display and the last line of the theorem
\[
\left\Vert b^{a}\right\Vert _{BMO}\leq2L_{a}\left\Vert f\right\Vert _{BMO}.
\]
Moreover, $b\in L^{\infty}$ if and only if $f\in L^{\infty}$.
\end{thm}

Although $L_{+}^{\infty}$ is smaller than $\bigcap_{a\geq1}\sqrt[a]{BMO}$,
the next theorem shows that the bounded norms can be achieved by the functions in this intersection.
\begin{thm}
\label{thm:limit}Suppose that $b\in L_{loc}^{1}\left(\mathbb{R}^{n}\right)$
is non-negative and is not almost everywhere constant.
Then
\begin{equation}
\lim_{a\rightarrow\infty}\left\Vert b^{a}\right\Vert _{BMO}^{\frac{1}{a}}=\left\Vert b\right\Vert _{L^{\infty}}.\label{eq:limit}
\end{equation}
In particular, if $b$ is unbounded then
$\left\Vert b^{a}\right\Vert _{BMO}^{\frac{1}{a}}\rightarrow\infty$
as $a\rightarrow\infty$.
\end{thm}

Theorem \ref{thm:limit} is similar to the well-known fact that on
a finite measure space the $L^{p}$ norm of a function tends to its
$L^{\infty}$ norm as $p\rightarrow\infty$. Additionally, we must require $b$ to be non-constant in Theorem
\ref{thm:limit}. Indeed, if $b$ is equal almost everywhere to a
constant $c>0$, then $\left\Vert b^{a}\right\Vert _{BMO}=0$ for
every $a>0$ but $\left\Vert b\right\Vert _{L^{\infty}}=c$.
\begin{cor}
\label{cor:bounded}We have
\[
L_{+}^{\infty}=\left\{ b\in\bigcap_{a\geq1}\sqrt[a]{BMO}:\sup_{a\geq1}\left\Vert b^{a}\right\Vert _{BMO}^{\frac{1}{a}}<\infty\right\} .
\]
\end{cor}

Notice that $\left\Vert b^{a}\right\Vert _{BMO}^{\frac{m}{a}}$ is
the factor in (\ref{eq:commutator}). Theorem \ref{thm:limit} says
that, as $a\rightarrow\infty$, this factor tends to $\left\Vert b\right\Vert _{L^{\infty}}^{m}$
if $b$ is bounded and not constant, and tends to infinity if $b$
is unbounded. The implicit constant in (\ref{eq:commutator}) may
also depend on $a$.

Now we state some supplementary results, then prove Theorems \ref{thm:proper},
\ref{thm:log}, \ref{thm:limit} and Corollary \ref{cor:bounded} in
Section \ref{sec:Proofs}. The first lemma says that the function
$t\mapsto t^{\theta}$ is H\"older continuous of order $\theta$ on
$\left[0,\infty\right)$ with constant $1$. This fact is stated in
\cite[p.~8]{JohnsonNeugebauer1993}. We include a simple proof.
\begin{lem}
\label{lem:Holder}Suppose that $s,t\geq0$ and $0<\theta\leq1$.
Then
\begin{equation}
\left|s^{\theta}-t^{\theta}\right|\leq\left|s-t\right|^{\theta}.\label{eq:Holder}
\end{equation}
\end{lem}

\begin{proof}
We can assume that $s>t\geq0$. First notice that $\tau^{\theta}\geq\tau$
for any $\tau\in\left[0,1\right]$. Moreover, the numbers
$\frac{t}{s}$ and $\frac{s-t}{s}$ belong to $\left[0,1\right]$.
Hence,
\[
\frac{t^{\theta}+\left(s-t\right)^{\theta}}{s^{\theta}}=\left(\frac{t}{s}\right)^{\theta}+\left(\frac{s-t}{s}\right)^{\theta}\geq\frac{t}{s}+\frac{s-t}{s}=1.
\]
Therefore, $s^{\theta}\leq t^{\theta}+\left(s-t\right)^{\theta}$,
and so $\left|s^{\theta}-t^{\theta}\right|=s^{\theta}-t^{\theta}\leq\left(s-t\right)^{\theta}$.
\end{proof}
The next lemma is \cite[Lemma 1]{JohnsonNeugebauer1993}. In \cite[p.~5]{JohnsonNeugebauer1993}
this lemma is applied to the functions $\sqrt{x}$ and $\frac{1}{2}\big(x+\sqrt{x^{2}+4}\big)$,
where the derivative of the second function is bounded by $1$. We
use it in the same way in Section \ref{sec:Proofs}. The Borel functions $F:\mathbb{C}\rightarrow\mathbb{C}$
such that $F\circ g\in BMO$ for every complex valued $g\in BMO$
are also described in \cite[Theorem 1]{BourdaudLanzaSickel2002}.
\begin{lem}
\label{lem:JN}Suppose that $0<\alpha\leq1$, $L\geq0$, and that
$\phi:\mathbb{R}\rightarrow\mathbb{R}$ satisfies
\begin{equation}
\left|\phi\left(s\right)-\phi\left(t\right)\right|\leq L\left|s-t\right|^{\alpha}\quad\text{for all }s,t\in\mathbb{R}.\label{eq:phi}
\end{equation}
If $f\in BMO$, then $\phi\circ f\in BMO$ and $\left\Vert \phi\circ f\right\Vert _{BMO}\leq2L\left\Vert f\right\Vert _{BMO}^{\alpha}$.
\end{lem}

The next lemma shows that the classes $\sqrt[a]{BMO}$ decrease as
$a$ increases.
\begin{lem}\label{lem:nested}
Suppose that $0<a<a'$ and $b\in\sqrt[a']{BMO}$. Then
$b\in\sqrt[a]{BMO}$ and
\[
\|b^{a}\|_{BMO}\le 2\,\|b^{a'}\|_{BMO}^{a/a'}.
\]
Consequently,
\[
\bigcap_{k=1}^{\infty}\sqrt[k]{BMO}
=\bigcap_{a\ge1}\sqrt[a]{BMO}
=\bigcap_{a>0}\sqrt[a]{BMO}.
\]
\end{lem}
\begin{proof}
Let $\theta=a/a'\in(0,1)$ and $\phi(t)=|t|^{\theta}$ for $t\in\mathbb{R}$.
By Lemma~\ref{lem:Holder} applied to $|s|,|t|\ge0$,
\[
|\phi(s)-\phi(t)|\le\big||s|-|t|\big|^{\theta}\le|s-t|^{\theta}
\qquad\text{for all } s,t\in\mathbb{R},
\]
so $\phi$ satisfies (\ref{eq:phi}) with $\alpha=\theta$ and $L=1$.
Since $b\ge0$, we have $b^{a}=\phi\circ b^{a'}$ almost everywhere, and
$b^{a'}\in BMO$. Hence Lemma~\ref{lem:JN} implies $b\in\sqrt[a]{BMO}$ and the
stated inequality.

Therefore, if $b\in\bigcap_{k=1}^{\infty}\sqrt[k]{BMO}$ and $a>0$, then choosing
$k\in\mathbb{N}$ with $k>a$ we get $b\in\sqrt[k]{BMO}\subseteq\sqrt[a]{BMO}$. Hence
\[
\bigcap_{k=1}^{\infty}\sqrt[k]{BMO}\subseteq\bigcap_{a>0}\sqrt[a]{BMO}
\subseteq\bigcap_{a\ge1}\sqrt[a]{BMO}\subseteq\bigcap_{k=1}^{\infty}\sqrt[k]{BMO}.
\]
\end{proof}

It is also well known that $\log\left|x\right|$ is in $BMO$ (again see
\cite{Grafakos2024}).
\begin{lem}
\label{lem:log}Let $\ell\left(x\right)=\log\frac{1}{\left|x\right|}$
for $x\in\mathbb{R}^{n}\setminus\left\{ 0\right\} $. Then $\ell\in BMO$.
\end{lem}

Finally, in the proof of Theorem \ref{thm:limit} we use the following
elementary inequality (see, e.g., \cite[p.~202]{BrezisNirenberg1995}). We include the proof.
\begin{lem}
\label{lem:oscillation}Suppose that $Q$ is a cube and $f\in L^{1}\left(Q\right)$.
Then
\[
\fint_{Q}\fint_{Q}\left|f\left(x\right)-f\left(y\right)\right|dydx\leq2\fint_{Q}\left|f-f_{Q}\right|dx.
\]
\end{lem}

\begin{proof}
We have 
\[
\left|f\left(x\right)-f\left(y\right)\right|\leq\left|f\left(x\right)-f_{Q}\right|+\left|f_{Q}-f\left(y\right)\right|.
\]
Taking the average over $Q\times Q$ and using Tonelli's theorem,
\begin{align*}
\fint_{Q}\fint_{Q}\left|f\left(x\right)-f\left(y\right)\right|dydx & \leq\fint_{Q}\left|f\left(x\right)-f_{Q}\right|dx+\fint_{Q}\left|f_{Q}-f\left(y\right)\right|dy\\
 & =2\fint_{Q}\left|f-f_{Q}\right|dx.\qedhere
\end{align*}
\end{proof}

\section{Proofs\label{sec:Proofs}}
\begin{proof}[Proof of Theorem \ref{thm:proper}]
(a) Let $b\in L_{+}^{\infty}$, $a>0$ and $M=\left\Vert b\right\Vert _{L^{\infty}}$.
Then $b\in L_{loc}^{1}\left(\mathbb{R}^{n}\right)$, $b\geq0$, and
$0\leq b^{a}\leq M^{a}$ almost everywhere. Hence $b^{a}\in L_{loc}^{1}\left(\mathbb{R}^{n}\right)$
and $0\leq\left(b^{a}\right)_{Q}\leq M^{a}$ for every cube $Q$.
Since $b\left(x\right)^{a}$ and $\left(b^{a}\right)_{Q}$ both belong
to the interval $\left[0,M^{a}\right]$ for almost every $x\in Q$,
we have $\left|b\left(x\right)^{a}-\left(b^{a}\right)_{Q}\right|\leq M^{a}$
for almost every $x\in Q$. Hence,
\[
\fint_{Q}\left|b^{a}-\left(b^{a}\right)_{Q}\right|dx\leq M^{a}
\]
for every cube $Q$. Thus, $b^{a}\in BMO$, which means that $b\in\sqrt[a]{BMO}$,
and $\left\Vert b^{a}\right\Vert _{BMO}\leq M^{a}=\left\Vert b\right\Vert _{L^{\infty}}^{a}$.

(b) First we show that $b_{0}$ is non-negative and unbounded. If
$0<\left|x\right|<e^{-1}$ then $\log\frac{1}{\left|x\right|}>1$,
so $b_{0}\left(x\right)=\log\log\frac{1}{\left|x\right|}>0$. For
all other $x$ we have $b_{0}\left(x\right)=0$. Hence $b_{0}\geq0$.
Let $M$ be any positive number. Then $e^{M}>1$, so $\exp\left(-e^{M}\right)<e^{-1}$.
If $0<\left|x\right|<e^{-1}$, then $b_{0}\left(x\right)>M$ if and
only if $\log\frac{1}{\left|x\right|}>e^{M}$ if and only if $\left|x\right|<\exp\left(-e^{M}\right)$.
For all other $x$ we have $b_{0}\left(x\right)=0<M$. Therefore,
\[
\left\{ x:b_{0}\left(x\right)>M\right\} =\left\{ x:0<\left|x\right|<\exp\left(-e^{M}\right)\right\} ,
\]
and this set has positive measure. Since $M>0$ is arbitrary, $b_{0}$
is unbounded.

Next let $\ell$ be the function in Lemma \ref{lem:log}, and for
$a>0$ define
\[
\psi_{a}\left(t\right)=\left(\log\max\left\{ t,1\right\} \right)^{a},\quad t\in\mathbb{R}.
\]
Notice that $\log\max\left\{ t,1\right\} \geq0$, so $\psi_{a}$ is
well-defined, and that $\psi_{a}\left(t\right)=0$ for $t\leq1$.
We show that
\begin{equation}
b_{0}^{a}=\psi_{a}\circ\ell\quad\text{on }\mathbb{R}^{n}\setminus\left\{ 0\right\} .\label{eq:composition}
\end{equation}
If $0<\left|x\right|<e^{-1}$ then $\ell\left(x\right)>1$ and $\psi_{a}\left(\ell\left(x\right)\right)=\big(\log\log\frac{1}{\left|x\right|}\big)^{a}=b_{0}\left(x\right)^{a}$.
If $\left|x\right|\geq e^{-1}$ then $\ell\left(x\right)\leq1$ and
$\psi_{a}\left(\ell\left(x\right)\right)=0=b_{0}\left(x\right)^{a}$.
This proves (\ref{eq:composition}).

Next consider $a\geq1$, and let $L_{a}$ be defined by (\ref{eq:La}).
We show that
\begin{equation}
\left|\psi_{a}\left(s\right)-\psi_{a}\left(t\right)\right|\leq L_{a}\left|s-t\right|\quad\text{for all }s,t\in\mathbb{R}.\label{eq:psi}
\end{equation}
Notice that for every $\sigma>0$
\begin{equation}
a\sigma^{a-1}e^{-\sigma}\leq L_{a}.\label{eq:sigma}
\end{equation}
Indeed, if $a=1$ this is $e^{-\sigma}\leq1$. If $a>1$, the function
$g\left(\sigma\right)=\sigma^{a-1}e^{-\sigma}$ is increasing on $\left(0,a-1\right)$
and decreasing on $\left(a-1,\infty\right)$. Hence $g\left(\sigma\right)\leq g\left(a-1\right)=\left(\frac{a-1}{e}\right)^{a-1}$
for every $\sigma>0$, which gives (\ref{eq:sigma}).

The function $\psi_{a}$ is continuous on $\mathbb{R}$, and for $t>1$
we have $\psi_{a}\left(t\right)=\left(\log t\right)^{a}$. Hence $\psi_{a}$
is differentiable on $\left(1,\infty\right)$ and, by (\ref{eq:sigma})
with $\sigma=\log t>0$,
\[
0\leq\psi_{a}'\left(t\right)=\frac{a\left(\log t\right)^{a-1}}{t}=a\sigma^{a-1}e^{-\sigma}\leq L_{a}\quad\text{for every }t>1.
\]
Let $s<t$. If $t\leq1$ then $\psi_{a}\left(s\right)=\psi_{a}\left(t\right)=0$.
If $t>s\geq1$ then applying the mean value theorem on $\psi_{a}$
we get $\xi\in\left(s,t\right)$ such that $\left|\psi_{a}\left(t\right)-\psi_{a}\left(s\right)\right|=\psi_{a}'\left(\xi\right)\left(t-s\right)\leq L_{a}\left(t-s\right)$.
If $t>1>s$ then $\psi_{a}\left(s\right)=\psi_{a}\left(1\right)=0$
and, by the previous case,
\[
\left|\psi_{a}\left(t\right)-\psi_{a}\left(s\right)\right|=\left|\psi_{a}\left(t\right)-\psi_{a}\left(1\right)\right|\leq L_{a}\left(t-1\right)\leq L_{a}\left(t-s\right).
\]
This proves (\ref{eq:psi}).

Now consider $0<a<1$. We show that
\begin{equation}
\left|\psi_{a}\left(s\right)-\psi_{a}\left(t\right)\right|\leq\left|s-t\right|^{a}\quad\text{for all }s,t\in\mathbb{R}.\label{eq:psiHolder}
\end{equation}
We have $\psi_{a}=\left(\psi_{1}\right)^{a}$ and $\psi_{1}\geq0$.
Hence, by Lemma \ref{lem:Holder} with $\theta=a$ and by (\ref{eq:psi})
with $L_{1}=1$,
\[
\left|\psi_{a}\left(s\right)-\psi_{a}\left(t\right)\right|=\left|\psi_{1}\left(s\right)^{a}-\psi_{1}\left(t\right)^{a}\right|\leq\left|\psi_{1}\left(s\right)-\psi_{1}\left(t\right)\right|^{a}\leq\left|s-t\right|^{a}.
\]

Finally we are ready to show that $b_{0}\in\sqrt[a]{BMO}$ for every
$a>0$. By Lemma \ref{lem:log} we have $\ell\in BMO$. Let $a>0$.
If $a\geq1$, then by (\ref{eq:psi}) the function $\psi_{a}$ satisfies
the hypothesis of Lemma \ref{lem:JN} with $\alpha=1$ and $L=L_{a}$.
If $0<a<1$, then by (\ref{eq:psiHolder}) the function $\psi_{a}$
satisfies the hypothesis of Lemma \ref{lem:JN} with $\alpha=a$ and
$L=1$. In both cases Lemma \ref{lem:JN} gives $\psi_{a}\circ\ell\in BMO$.
By (\ref{eq:composition}) we have $b_{0}^{a}=\psi_{a}\circ\ell$
almost everywhere, so $b_{0}^{a}\in BMO$ for every $a>0$. Setting
$a=1$ we get $b_{0}\in BMO\subseteq L_{loc}^{1}\left(\mathbb{R}^{n}\right)$.
Since $b_{0}\in L_{loc}^{1}\left(\mathbb{R}^{n}\right)$, $b_{0}\geq0$
and $b_{0}^{a}\in BMO$, by (\ref{eq:root}) we get $b_{0}\in\sqrt[a]{BMO}$
for every $a>0$. This completes the proof of (b).
\end{proof}
\begin{proof}[Proof of Theorem \ref{thm:log}]
Similar to the proof of Theorem \ref{thm:proper}. For $a>0$ define
\[
\phi_{a}\left(t\right)=\left(\log\left(e+\left|t\right|\right)\right)^{a},\quad t\in\mathbb{R}.
\]
Notice that $b^{a}=\phi_{a}\circ f$.

First consider $a\geq1$. We show that
\begin{equation}
\left|\phi_{a}\left(s\right)-\phi_{a}\left(t\right)\right|\leq L_{a}\left|s-t\right|\quad\text{for all }s,t\in\mathbb{R}.\label{eq:phia}
\end{equation}
The function $\phi_{a}$ is continuous on $\left[0,\infty\right)$
and differentiable on $\left(0,\infty\right)$, and by (\ref{eq:sigma})
with $\sigma=\log\left(e+t\right)>0$,
\[
0\leq\phi_{a}'\left(t\right)=\frac{a\left(\log\left(e+t\right)\right)^{a-1}}{e+t}=a\sigma^{a-1}e^{-\sigma}\leq L_{a}\quad\text{for any }t>0.
\]
Hence, by the mean value theorem, for all $s,t\geq 0$, $\left|\phi_{a}\left(s\right)-\phi_{a}\left(t\right)\right|\leq L_{a}\left|s-t\right|$. Thus, we get
\[
\left|\phi_{a}\left(s\right)-\phi_{a}\left(t\right)\right|=\left|\phi_{a}\left(\left|s\right|\right)-\phi_{a}\left(\left|t\right|\right)\right|\leq L_{a}\big|\left|s\right|-\left|t\right|\big|\leq L_{a}\left|s-t\right|.
\]
This proves (\ref{eq:phia}).

Now consider $0<a<1$. We have $\phi_{a}=\left(\phi_{1}\right)^{a}$
and $\phi_{1}\geq0$. Hence, by Lemma \ref{lem:Holder} with $\theta=a$
and by (\ref{eq:phia}) with $L_{1}=1$, for all $s,t\in\mathbb{R}$,
\begin{equation}
\left|\phi_{a}\left(s\right)-\phi_{a}\left(t\right)\right|=\left|\phi_{1}\left(s\right)^{a}-\phi_{1}\left(t\right)^{a}\right|\leq\left|\phi_{1}\left(s\right)-\phi_{1}\left(t\right)\right|^{a}\leq\left|s-t\right|^{a}.\label{eq:phiaHolder}
\end{equation}

Let $a>0$. If $a\geq1$, then by (\ref{eq:phia}) the function $\phi_{a}$
yields the hypothesis of Lemma \ref{lem:JN} with $\alpha=1$ and
$L=L_{a}$. If $0<a<1$, then by (\ref{eq:phiaHolder}) the function
$\phi_{a}$ satisfies the hypothesis of Lemma \ref{lem:JN} with $\alpha=a$
and $L=1$. Therefore, Lemma \ref{lem:JN} implies that $b^{a}=\phi_{a}\circ f\in BMO$; and if $a\geq1$ then together with (\ref{eq:phia}) it gives $\left\Vert b^{a}\right\Vert _{BMO}\leq2L_{a}\left\Vert f\right\Vert _{BMO}$.
Setting $a=1$ we get $b\in BMO\subseteq L_{loc}^{1}\left(\mathbb{R}^{n}\right)$, and so $b\in\sqrt[a]{BMO}$ for
every $a>0$.

Finally, since $e^{b}-e = \left|f\right|$, it is trivial that $b\in L^{\infty}$ if and only if $f\in L^{\infty}$.
\end{proof}
\begin{proof}[Proof of Theorem \ref{thm:limit}] 
Let $S=\left\Vert b\right\Vert _{L^{\infty}}\in\left[0,\infty\right]$.
Since $b\geq0$, we have
\[
S=\inf\left\{ M\geq0:\left|\left\{ x:b\left(x\right)>M\right\} \right|=0\right\} .
\] This implies that if $0\leq T<S$ then $\left|\left\{ x:b\left(x\right)>T\right\} \right|>0$. Furthermore, if $S<\infty$ then $b\leq S$ almost
everywhere.

First we show that $\limsup_{a\rightarrow\infty}\left\Vert b^{a}\right\Vert _{BMO}^{1/a}\leq S$. This is trivial if $S=\infty$. If $S<\infty$ then $b\in L_{+}^{\infty}$
and by Theorem \ref{thm:proper} (a) we have $\left\Vert b^{a}\right\Vert _{BMO}^{1/a}\leq S$
for any $a>0$.

Now we show that $\liminf_{a\rightarrow\infty}\left\Vert b^{a}\right\Vert _{BMO}^{1/a}\geq S$.
Notice that $S>0$ because $b$ is not almost everywhere constant. We claim that there exists $\tau\in\left(0,S\right)$
such that
\begin{equation}
\left|\left\{ x:b\left(x\right)<\tau\right\} \right|>0.\label{eq:tau}
\end{equation}
Suppose that (\ref{eq:tau}) is false for every $\tau\in\left(0,S\right)$.
If $S=\infty$, then $\left|\left\{ x:b\left(x\right)<k\right\} \right|=0$
for every $k\in\mathbb{N}$, which is impossible. So, $S<\infty$, and thus
\[
\left\{ x:b\left(x\right)<S\right\} =\bigcup_{k\in\mathbb{N},\,k>1/S}\left\{ x:b\left(x\right)<S-\tfrac{1}{k}\right\} ,
\]
and all the sets in the union have measure zero.
Hence $b\geq S$ almost everywhere. Thus, by the definition of $S$,
we get $b=S$ almost everywhere, which contradicts the hypothesis
that $b$ is not almost everywhere constant. This proves
the claim.

Fix $\tau\in\left(0,S\right)$ such that (\ref{eq:tau}) holds, and
let $T$ be any number such that $\tau<T<S$. Then $\left|\left\{ x:b\left(x\right)>T\right\} \right|>0$. Hence, there exists $N$ such that the cube $Q=\left[-N,N\right]^{n}$
satisfies $\left|E_{1}\right|>0$ and $\left|E_{2}\right|>0$, where
\[
E_{1}=\left\{ x\in Q:b\left(x\right)>T\right\} \quad\text{and}\quad E_{2}=\left\{ x\in Q:b\left(x\right)<\tau\right\} .
\]
Let $\epsilon_{1}=\frac{\left|E_{1}\right|}{\left|Q\right|}$ and
$\epsilon_{2}=\frac{\left|E_{2}\right|}{\left|Q\right|}$. Notice
that $Q$, $\epsilon_{1}$ and $\epsilon_{2}$ do not depend on $a$.

Let $a>0$. We claim that
\begin{equation}
\left\Vert b^{a}\right\Vert _{BMO}\geq\epsilon_{1}\epsilon_{2}\left(T^{a}-\tau^{a}\right).\label{eq:lower}
\end{equation}
If $b\notin\sqrt[a]{BMO}$ then $\left\Vert b^{a}\right\Vert _{BMO}=\infty$,  and (\ref{eq:lower}) holds. If $b\in\sqrt[a]{BMO}$
then $b^{a}\in L^{1}\left(Q\right)$. Since $\tau<T$, $E_{1}\times E_{2}$ and $E_{2}\times E_{1}$
are disjoint subsets of $Q\times Q$, and on both of them we have
$\left|b\left(x\right)^{a}-b\left(y\right)^{a}\right|\geq T^{a}-\tau^{a}$.
Hence, by Lemma \ref{lem:oscillation},
\begin{align*}
2\left\Vert b^{a}\right\Vert _{BMO} & \geq2\fint_{Q}\left|b^{a}-\left(b^{a}\right)_{Q}\right|dx\geq\frac{1}{\left|Q\right|^{2}}\int_{Q}\int_{Q}\left|b\left(x\right)^{a}-b\left(y\right)^{a}\right|dydx\\
 & \geq\frac{1}{\left|Q\right|^{2}}\left(\int_{E_{1}}\int_{E_{2}}\left(T^{a}-\tau^{a}\right)dydx+\int_{E_{2}}\int_{E_{1}}\left(T^{a}-\tau^{a}\right)dydx\right)\\
 & =2\epsilon_{1}\epsilon_{2}\left(T^{a}-\tau^{a}\right),
\end{align*}
which proves (\ref{eq:lower}). Since $0<\frac{\tau}{T}<1$, for $a\geq1$ by (\ref{eq:lower}) we have
\[
\left\Vert b^{a}\right\Vert _{BMO}^{\frac{1}{a}}\geq T\left(\epsilon_{1}\epsilon_{2}\right)^{\frac{1}{a}}\left(1-\left(\frac{\tau}{T}\right)^{a}\right)^{\frac{1}{a}}\geq T\left(\epsilon_{1}\epsilon_{2}\right)^{\frac{1}{a}}\left(1-\frac{\tau}{T}\right)^{\frac{1}{a}}.
\]
Since $\epsilon_{1}\epsilon_{2}>0$ and $1-\frac{\tau}{T}>0$ do not
depend on $a$, the right side tends to $T$ as $a\rightarrow\infty$.
Hence $\liminf_{a\rightarrow\infty}\left\Vert b^{a}\right\Vert _{BMO}^{1/a}\geq T$.
Since $T$ is an arbitrary number in $\left(\tau,S\right)$, we get
$\liminf_{a\rightarrow\infty}\left\Vert b^{a}\right\Vert _{BMO}^{1/a}\geq S$.
This proves (\ref{eq:limit}).
\end{proof}
\begin{proof}[Proof of Corollary \ref{cor:bounded}]
If $b\in L_{+}^{\infty}$ then by Theorem \ref{thm:proper} (a) we
have $b\in\bigcap_{a\geq1}\sqrt[a]{BMO}$ and $\sup_{a\geq1}\left\Vert b^{a}\right\Vert _{BMO}^{1/a}\leq\left\Vert b\right\Vert _{L^{\infty}}<\infty$.
Conversely, suppose that $b\in\bigcap_{a\geq1}\sqrt[a]{BMO}$ and
$\sup_{a\geq1}\left\Vert b^{a}\right\Vert _{BMO}^{1/a}<\infty$. Then
$b\in L_{loc}^{1}\left(\mathbb{R}^{n}\right)$ and $b\geq0$. If $b$
is equal almost everywhere to a constant $c$, then $0\leq c<\infty$
and $b\in L_{+}^{\infty}$. Otherwise, by Theorem \ref{thm:limit},
\[
\left\Vert b\right\Vert _{L^{\infty}}=\lim_{a\rightarrow\infty}\left\Vert b^{a}\right\Vert _{BMO}^{\frac{1}{a}}\leq\sup_{a\geq1}\left\Vert b^{a}\right\Vert _{BMO}^{\frac{1}{a}}<\infty.
\]
\end{proof}
\bibliographystyle{plain}
\bibliography{refs}

\end{document}